\documentclass[11pt]{amsart}
\usepackage{amsmath,amssymb,microtype,needspace}
\usepackage{xcolor,tikz}
\usetikzlibrary{arrows.meta,calc,decorations.markings}
\definecolor{fixedblue}{RGB}{0,92,154}
\definecolor{curvewarm}{RGB}{165,80,74}
\definecolor{curvecool}{RGB}{51,119,110}
\usepackage[hidelinks]{hyperref}
\allowdisplaybreaks[2]
\newtheorem{thm}{Theorem}[section]
\newtheorem{lem}[thm]{Lemma}
\newtheorem{prop}[thm]{Proposition}
\theoremstyle{remark}
\newtheorem{rmk}[thm]{Remark}
\newtheorem{remark}[thm]{Remark}
\newcommand{\Z}{\mathbb Z}
\newcommand{\x}{\times}
\newcommand{\id}{\mathrm{id}}
\newcommand{\Int}{\operatorname{int}}
\newcommand{\SW}{\operatorname{SW}}
\newcommand{\PD}{\operatorname{PD}}

\begin{document}

\title[Surface knots with aspherical complements]
{Surface knots in $S^4$ with aspherical complements}
\author[R. \.{I}. Baykur]{R. \.{I}nan\c{c} Baykur}
\address{Department of Mathematics and Statistics, University of Massachusetts, Amherst, MA 01003, USA}
\email{inanc.baykur@umass.edu}
\date{}

\begin{abstract}
We construct smooth surface knots of every positive genus in $S^4$
with aspherical complements, answering a question by Hosokawa
and Kawauchi from 1979. In genus one there are infinitely many examples
with pairwise nondiffeomorphic compact exteriors and incompressible
boundary.
\end{abstract}
\maketitle

\section{Introduction}

The complement of every knot in $S^3$ is aspherical, whereas for surfaces in $S^4$, this already fails for the unknotted examples of positive genus: their exteriors have fundamental group $\Z$ and nonzero second homology.
Indeed, Fox asked in 1962~\cite[Problem~37]{Fox} whether a knotted $S^2$ in $S^4$
can have aspherical complement; see also~\cite[p.~377]{Lomonaco}.
In 1979, Hosokawa and Kawauchi~\cite[p.~245]{HK} asked whether a closed orientable surface of positive genus in $S^4$ can have aspherical complement.
Martelli~\cite[Question~2]{Martelli} recently asked for
a single knotted torus with this property; see also Hillman's question in~\cite[Problem~14]{BIRS}. The goal of this note is to construct such surfaces in every positive genus.

For a smooth closed connected orientable surface $F\subset S^4$, write $E(F)=S^4\setminus\Int\nu F$ for its compact exterior.

\begin{thm}\label{thm:main}
For every $g\ge1$ there is a smooth surface of genus $g$
in $S^4$ with aspherical exterior. In genus one there are infinitely
many examples with pairwise nondiffeomorphic compact exteriors.
The torus exteriors have incompressible boundary.
\end{thm}

The asphericity of our examples is a byproduct of our recent work
in~\cite{Asph}. In Section~\ref{sec:construction} we carry out equivariant torus surgeries in aspherical $4$--manifolds to obtain surface knots in their $S^4$ quotients,
and in Section~\ref{sec:asphericity} we prove asphericity of their
complements. We also give presentations for the torus complement
groups in Remark~\ref{rmk:groups}. Proposition~\ref{prop:SW}
distinguishes infinitely many genus--$1$ examples via Seiberg--Witten invariants of their double branched covers, and the torus surgery argument in
Lemma~\ref{lem:surgeries} distinguishes the compact exteriors.

\subsection*{Conventions}
All manifolds and maps in this note are smooth, and homology groups are taken with integer
coefficients. We write $[a,b]=aba^{-1}b^{-1}$ for commutators.
We write $\Sigma_g^b$ for the compact connected oriented
surface of genus $g$ with $b$ boundary components, and $\Sigma_g=\Sigma_g^0$.
A boundary submanifold is called
\emph{incompressible} if its inclusion induces an injection on fundamental
groups.
A framed torus surgery of slope $p\mu+q\lambda$ sends the meridian
of the attached $T^2\x D^2$ to that primitive class; $\mu$ is the
original meridian and $\lambda$ the pushoff of the chosen surgery
curve under the framing; we refer the reader to~\cite{Asph,FPS} for details.

\Needspace{9\baselineskip}
\subsection*{Acknowledgements}
The author was partially supported by NSF grant DMS-2506431 and by a Simons Foundation Travel Grant.
We thank Akio Kawauchi, Cameron Gordon and Bruno Martelli for kind comments and
questions on an earlier draft of this article, and Chuck Livingston for
bringing Lomonaco's work to our attention.
OpenAI's ChatGPT was used for figure generation, bibliography compilation, checks of the group presentations, and final editing. The author
is fully responsible for the writing and mathematical arguments in the paper.

\section{The equivariant surgery construction}\label{sec:construction}

To obtain our examples, we will perform the torus surgeries
considered in~\cite{FPS,Asph} in an equivariant setting.\footnote{A similar
construction appeared in my unpublished preprint circulated around
\mbox{2008}. Here we use the later surgery choices in~\cite{Nash}
to invoke the Kirby calculus argument of~\cite[Theorem~1]{Akbulut}
identifying the quotients with $S^4$. Other surgery choices also
descend to homotopy spheres, which I believe are standard, and
readily provide locally flat examples in $S^4$.}
Let $P_i,Q_i\cong\Sigma_1^1$, $i=1,2$, and set
$P=P_1\cup_C P_2$ and $Q=Q_1\cup_D Q_2$, so $P,Q\cong\Sigma_2$.
Let $\rho$ and $\sigma$ be the reflections interchanging the two
halves of $P$ and $Q$, respectively, and fixing $C$ and $D$ pointwise.
Write $X_0=P\x Q$ as the union of the four product blocks
$P_i\x Q_j$, for $i,j=1,2$. The involution $\tau=\rho\x\sigma$
preserves orientation and its fixed set is the torus $L=C\x D$.
Choose area forms $\omega_P$ and $\omega_Q$ on $P$ and $Q$ with
$\rho^*\omega_P=-\omega_P$ and $\sigma^*\omega_Q=-\omega_Q$,
and give $X_0$ the product symplectic form $\omega_P+\omega_Q$.
Then $\tau$ is anti-symplectic and $L$ is Lagrangian.

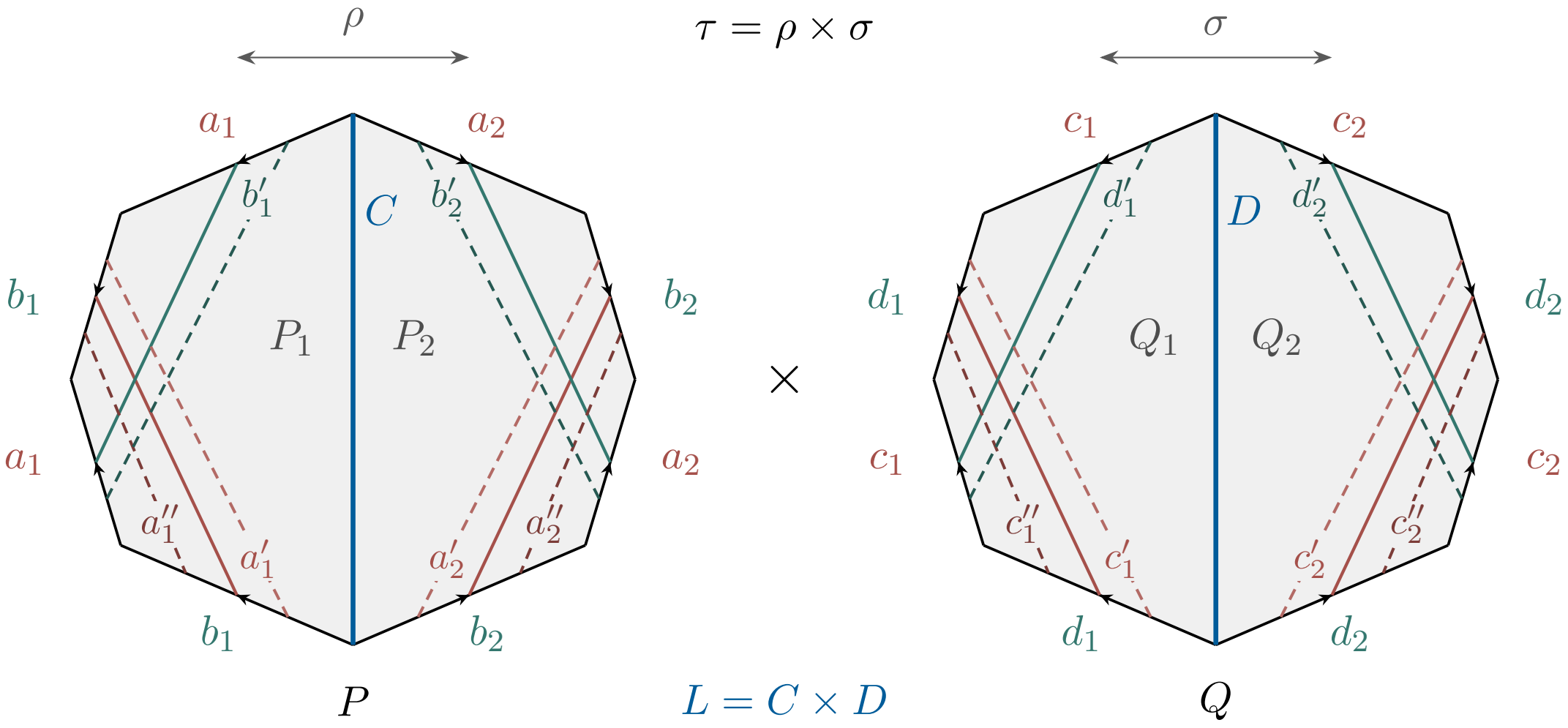
\begin{figure}[htbp]
\centering
\begingroup
\newcommand{\drawfactor}[5]{\foreach \reflect/\handle in {1/1,-1/2}{\begin{scope}[xscale=\reflect]
      \path[fill=black!6] (0,1.6)--(-1.4,1)--(-1.7,0)--(-1.4,-1)--(0,-1.6)--cycle;
      \draw[side] (0,1.6)--(-1.4,1);
      \draw[side] (-1.4,1)--(-1.7,0);
      \draw[side] (-1.4,-1)--(-1.7,0);
      \draw[side] (0,-1.6)--(-1.4,-1);
      \node[text=curvewarm] at (-.81,1.53) {$#1_{\handle}$};
      \node[text=curvecool] at (-1.98,.5) {$#2_{\handle}$};
      \node[text=curvewarm] at (-1.98,-.5) {$#1_{\handle}$};
      \node[text=curvecool] at (-.81,-1.53) {$#2_{\handle}$};
      \draw[generator,curvewarm] (-1.55,.5)--(-.7,-1.3);
      \draw[generator,curvecool] (-.7,1.3)--(-1.55,-.5);
      \draw[parallel,curvewarm!85!white] (-1.484,.72)--(-.392,-1.432);
      \draw[parallel,curvewarm!75!black] (-1.616,.28)--(-1.008,-1.168);
      \draw[parallel,curvecool!75!black] (-.392,1.432)--(-1.484,-.72);
      \node[curvelabel,text=curvewarm] at (-.57,-1.08) {$#1_{\handle}'$};
      \node[curvelabel,text=curvewarm!75!black] at (-1.16,-.87) {$#1_{\handle}''$};
      \node[curvelabel,text=curvecool!75!black] at (-.57,1.10) {$#2_{\handle}'$};
      \node[text=black!70] at (-.37,.25) {$#4_{\handle}$};
    \end{scope}
  }
  \draw[fixedblue,line width=1.25pt] (0,1.6)--(0,-1.6);
  \node[text=fixedblue,fill=black!6,inner sep=1pt] at (.17,1.02) {$#3$};
  \draw[<->,>=Stealth,black!65] (-.7,1.94)--(.7,1.94)
    node[midway,above=2pt] {$#5$};
}
\begin{tikzpicture}[
  x=1.50cm,y=1.50cm,font=\normalsize,
  side/.style={line width=.7pt,postaction={decorate},
    decoration={markings,mark=at position .5 with {\arrow{Stealth[length=3.2pt,width=3pt]}}}},
  generator/.style={line width=.8pt},
  parallel/.style={densely dashed,line width=.75pt},
  curvelabel/.style={font=\small,fill=black!6,inner sep=.8pt}
]
  \begin{scope}[shift={(-2.6,0)}]
    \drawfactor{a}{b}{C}{P}{\rho}
    \node at (0,-1.94) {$P$};
  \end{scope}
  \node[font=\Large] at (0,0) {$\times$};
  \node at (0,2.10) {$\tau=\rho\times\sigma$};
  \begin{scope}[shift={(2.6,0)}]
    \drawfactor{c}{d}{D}{Q}{\sigma}
    \node at (0,-1.94) {$Q$};
  \end{scope}
  \node[text=fixedblue] at (0,-1.94) {$L=C\times D$};
\end{tikzpicture}
\endgroup
\caption{The component curves $a_i',a_i'',b_i',c_i',c_i'',d_i'$
for the product Lagrangian tori in $P\x Q$, and the fixed locus
$C\x D$ of the anti-symplectic involution $\tau$.}
\label{fig:reflection}
\end{figure}

Choose oriented curves $a_1,b_1\subset P_1$ and $c_1,d_1\subset Q_1$,
the two curves in each pair meeting transversally once. Give their reflected images $a_2,b_2$ and
$c_2,d_2$ the orientations induced by $\rho$ and $\sigma$, respectively.
Intersection signs reverse on the reflected halves.
Primes denote the parallel copies in Figure~\ref{fig:reflection} and all product tori used below are Lagrangian with respect to the product symplectic form $\omega_P + \omega_Q$. We choose products of
annular Weinstein neighborhoods, so their product framings are
the Lagrangian framings used throughout.

The two orbits of product blocks under $\tau$ are
$\{P_1\x Q_1,P_2\x Q_2\}$ and $\{P_1\x Q_2,P_2\x Q_1\}$.
We take $W=P_1\x Q_1$ and $P_1\x Q_2$ as representatives and identify
the latter with $W$ via $\id\x\sigma$. This identification fixes
$P_1\x D$ pointwise. On $C\x Q_1$, the point $(x,y)$ is identified
by $\tau$ with $(x,\sigma(y))$, which $\id\x\sigma$ sends back to
$(x,y)$. Thus the gluing is the identity on both faces.
Since $\id\x\sigma$ reverses orientation, rounding corners gives
\begin{equation}\label{eq:double}
X_0/\tau\cong W\cup_{\id}(-W),\qquad W=P_1\x Q_1.
\end{equation}
We identify $P_1$ with $Q_1$ and exchange the two factors in the second
block. The gluing becomes the boundary map $\phi$ exchanging
$P_1\x\partial Q_1$ and $\partial P_1\x Q_1$ by identifying
corresponding points.

Let $N(p,q)$ be obtained from $P_1\x Q_1$ by surgeries on
$a_1'\x c_1'$ and $b_1'\x c_1''$, in the $a_1',b_1'$ directions,
with slopes $p\mu+\lambda$ and $q\mu+\lambda$, as in~\cite{Nash}.
The corresponding homotopy spheres are $N(p,q)\cup_\phi -N(r,s)$.
With the factors exchanged in the second block of~\eqref{eq:double},
we use the same two framed tori in both blocks.
The eight lifted surgeries, for $m\ge1$, are listed below;
in each row, $\tau$ exchanges the tori and their surgery curves,
preserving the product framings:
\begin{equation}\label{eq:surgeries}
\renewcommand{\arraystretch}{1.18}
\begin{array}{c@{\qquad}c@{\qquad}c}
\text{\underline{surgery tori}} & \text{\underline{surgery curves $\lambda$}} & \text{\underline{slope}}\\[3pt]
a_1'\x c_1',\quad a_2'\x c_2' & a_1',\ a_2' & \mu-\lambda\\
b_1'\x c_1'',\quad b_2'\x c_2'' & b_1',\ b_2' & m\mu-\lambda\\
a_2'\x c_1',\quad a_1'\x c_2' & c_1',\ c_2' & \mu+\lambda\\
a_2''\x d_1',\quad a_1''\x d_2' & d_1',\ d_2' & \mu+\lambda
\end{array}
\end{equation}

\noindent The factor exchange swaps the ordered normal coordinates of a
product torus and reverses its meridian, explaining the sign
change on the product blocks $P_i\x Q_j$ when $i\ne j$.

Write $(X_m,\tau_m)$ for the
resulting closed manifold and involution.
The surgeries miss $L$, and the involution extends by exchanging
the paired copies of $T^2\x D^2$. Its fixed set is inherited from $L$,
and we also denote it by $L$. By construction,
\begin{equation}\label{eq:nash}
Y_m:=X_m/\tau_m
\cong N(-1,-m)\cup_\phi -N(-1,-1)\cong S^4.
\end{equation}
Let $F_m\subset S^4$ be the image of $L$. Thus $X_m$ is the double
cover branched along $F_m$. When $m=1$, all eight are Luttinger surgeries, carried out
equivariantly with respect to $\tau$. Thus $X_1$ is symplectic,
$\tau_1$ is anti-symplectic, and $L$ is still Lagrangian.

In the order of~\eqref{eq:surgeries}, the following product tori
are dual to the surgery tori up to signs.
\begin{equation}\label{eq:dual-tori}
\begin{array}{cccc}
b_1\x d_1,&b_2\x d_2,&a_1\x d_1,&a_2\x d_2,\\
b_2\x d_1,&b_1\x d_2,&b_2\x c_1,&b_1\x c_2.
\end{array}
\end{equation}
Each meets the corresponding surgery torus transversally once and
misses the other seven. Puncturing it at the intersection point
shows that the meridian bounds in the common exterior. Thus inclusion
of this exterior into $P\x Q$ induces an isomorphism on $H_1$.
The selected longitudes give the basis
$a_1,b_1,a_2,b_2,c_1,d_1,c_2,d_2$, and each occurs with coefficient
$\pm1$ in its surgery slope. Hence $H_1(X_m)=0$.

Surgery preserves
$\chi=4$ and $\sigma=0$.
Choose $p_0,q_0$ in small collars of $C,D$, respectively, and
off those curves.
The genus--$2$ product surfaces that are still contained in $X_m$
\[
A=P\x\{q_0\},\qquad B=\{p_0\}\x Q
\]
have $A^2=B^2=0$ and $A\cdot B=1$, and form a basis of $H_2(X_m)$.
Consequently every $X_m$ has the integral homology and intersection
form of $S^2\x S^2$.

\Needspace{12\baselineskip}
\section{Asphericity of the exteriors}\label{sec:asphericity}

We use the following asphericity result from~\cite[Lemmas~4 and~5]{Asph}:

\begin{lem}\label{lem:blocks}
Let $\gamma_1,\gamma_2\subset P_1$ intersect transversally once, and let
$\eta_1,\eta_2\subset Q_1$ be disjoint parallel nonseparating curves.
In $P_1\x Q_1$, perform surgeries with the product framing on
$\gamma_j\x\eta_j$, with
slopes $\mu_1\pm\gamma_1$ and $m\mu_2\pm\gamma_2$, where $m\ge1$.
The resulting block is aspherical, and both product faces
$P_1\x\partial Q_1$ and $\partial P_1\x Q_1$ are incompressible.
\end{lem}

For $m=1$, each block is a punctured torus bundle over a punctured
torus, where the surgeries change the fiber monodromies by Dehn twists.

\begin{proof}[Proof of the existence and boundary assertions of Theorem~\ref{thm:main}]
We apply Lemma~\ref{lem:blocks} to $P_i\x Q_i$ with the factors in the
given order. For $P_i\x Q_j$ with $i\ne j$, we exchange the factors
and apply the lemma with $m=1$.

Let us set $\widehat E_m=X_m\setminus\Int\nu L$ and $E_m=E(F_m)$.
Drilling $L$ truncates each product block's corner and separates its two
attaching faces by a new $T^2\x I$ boundary strip. The truncated
block is diffeomorphic to the old block with its corner rounded,
and the truncated faces remain incompressible.
Gluing the four truncated blocks cyclically along these disjoint
aspherical faces gives an aspherical $\widehat E_m$ by
\cite[Theorem~1B.11]{Hatcher}. Its free quotient $E_m$, consisting
of two blocks glued along two disjoint faces, is therefore aspherical as well.

The face $P_1\x D$ meets $\partial E_m=(C\x D)\x S^1$ in
$(C\x D)\x\{*\}$. A boundary loop that contracts in $E_m$ has zero algebraic intersection with this face, hence zero winding number in the meridional $S^1$. It is therefore homotopic within $\partial E_m$ to a loop in $C\x D$. Now $C\x D$ is incompressible in $P_1\x D$, since $C$ is the boundary of the punctured torus $P_1$.
The face $P_1\x D$ is itself incompressible in $E_m$ by the gluing theorem applied to the two quotient blocks. Hence, $\partial E_m$ is incompressible.

Lastly, for the higher genus assertion, take the connected sum of
$g\ge2$ copies of $F_1$. At each connected sum, glue the corresponding
exteriors along solid tori $\Delta\x S^1$ in their boundaries,
where $\Delta$ is the disk removed from each surface and $S^1$
is its normal circle. The cores of these solid tori are meridians
of infinite order, so the gluing regions are incompressible and
the same gluing argument as above proves asphericity of the resulting exterior.
\end{proof}

\begin{remark}
Here the asphericity also rules out the possibility of having an unknotted summand of positive genus.
The complement group has second homology $\Z^{2g}$, whereas this
rank can be at most $2h$ for a surface of genus $h$~\cite{GordonHomology}.
Since removing an unknotted summand would preserve this group while
reducing the genus, these higher genus examples are seen to be irreducible
in the sense of Livingston~\cite{Livingston}.
\end{remark}

\section{Infinitely many tori with aspherical complements}\label{sec:SW}

We now show that varying the paired torus surgeries of
Section~\ref{sec:construction} gives infinitely many tori $F_m$ with pairwise nondiffeomorphic compact exteriors.

For a closed manifold $X$ with the integral homology and intersection
form of $S^2\x S^2$, let $\SW_X(k)$ be the small perturbation
Seiberg--Witten invariant of a characteristic class $k\in H^2(X)$,
as in~\cite{FPS,BSS}. We will take absolute values to remove the homology orientation ambiguity.

\Needspace{9\baselineskip}
\begin{prop}\label{prop:SW}
For each $m\geq 1$, let $k\in H^2(X_m)$ be the unique integral cohomology class with
$k(A)=k(B)=2$. With compatible homology orientations, there are
integers $a,b,c$, with $c=\pm 1$, such that
\begin{equation}\label{eq:SW}
\SW_{X_{n+1}}(k)=a+bn+cn^2,\qquad \text{for each } n\ge0.
\end{equation}
Every basic class of $X_m$ belongs to $\{k,-k\}$. Consequently, the oriented diffeomorphism invariant
$q_m:=\max_{\ell}|\SW_{X_m}(\ell)|=|\SW_{X_m}(k)|$ is strictly
increasing for all sufficiently large~$m$.
\end{prop}

\begin{proof}
Our calculation uses the argument of~\cite{FPS} as in~\cite[Lemma~4.8]{BSS}.
For $i=1,2$, let $\Lambda_i\subset X_1$ be the core torus
$T^2\x\{0\}$ of the copy of $T^2\x D^2$ attached in the surgery
on $b_i'\x c_i''$. On $\partial\nu\Lambda_i$ we take
\[
\mu^*=\mu-\lambda,\qquad \lambda^*=\mu.
\]
Let $V$ be the common exterior of $\Lambda_1,\Lambda_2$ in $X_1$.
By the calculation in Section~\ref{sec:construction}, the two meridians
$\mu^*$ form a basis of $H_1(V)\cong\Z^2$, while both longitudes
$\lambda^*$ vanish in $H_1(V)$.
For $n\ge1$, simultaneous $1/n$ surgeries on the two core tori
give $X_{n+1}$, since
\[
\mu^*+n\lambda^*=(n+1)\mu-\lambda.
\]
For $r,s\in\Z$, let $X(r,s)$ be obtained by surgery on these tori
with slopes $\mu^*+r\lambda^*$ and $\mu^*+s\lambda^*$, respectively.
Since $A,B$ lie in $V$, the class $2\PD([A]+[B])$ extends $k|_V$
to $X(r,s)$. The new meridians still form a basis of $H_1(V)$, so
the core tori are nullhomologous and the extension is unique. Applying the gluing formula of
Morgan--Mrowka--Szab\'o~\cite{MMS} twice gives
\[
\SW_{X(r,s)}(k)=a+b_1r+b_2s+crs.
\]
Here $a=\SW_{X_1}(k)$, and $b_1,b_2,c$ are the sums of the
invariants over extensions of $k|_V$ after $0$-surgery
(slope $\lambda^*$) on $\Lambda_1$ alone, on $\Lambda_2$ alone,
and on both, respectively. For $n\ge0$ we have $X(n,n)=X_{n+1}$, which
gives~\eqref{eq:SW} with $b=b_1+b_2$.

To determine $c$, perform $0$-surgery on both core tori.
This undoes the original two Luttinger surgeries, leaving a
symplectic manifold $Z$ with $b_1(Z)=2$, $b_2^+(Z)=3$.
The restored product tori $T_i=b_i'\x c_i''$, $i=1,2$, are Lagrangian.
By adjunction on the symplectic surfaces $A,B\subset X_1$, we have
$K_{X_1}=k$. Since the symplectic forms on $X_1$ and $Z$ agree on
$V$, we have $K_Z|_V=k|_V$. The characteristic extensions of $k|_V$
to $Z$ differ from $K_Z$ by even integral combinations of
$\PD[T_1],\PD[T_2]$. They all have the same pairing with
the symplectic form as $K_Z$. Taubes' theorems~\cite{Taubes94,Taubes95}
show that $K_Z$ is the unique basic class with this pairing and
that $\SW_Z(K_Z)=\pm1$. Thus only $K_Z$ contributes to the sum,
giving $c=\pm1$.

For any basic class $\ell$ of $X_m$, adjunction on $A,B$ gives
$|\ell(A)|,|\ell(B)|\le2$, and nonnegative formal dimension gives
\[
2\ell(A)\ell(B)=\ell^2\ge8.
\]
Thus $(\ell(A),\ell(B))=\pm(2,2)$, so $\ell=\pm k$. By conjugation and~\eqref{eq:SW},
$q_{n+1}=|a+bn+cn^2|$, which is strictly increasing for large $n$ since $c\ne0$.
\end{proof}

\begingroup
\begin{remark}\label{rmk:groups}
The decomposition in Section~\ref{sec:asphericity} gives explicit
presentations for the torus complement groups. Kirk's local calculation~\cite[Theorem~9.2]{Kirk},
with the surgery relations added, gives
\begin{equation}\label{eq:block-group}
G_m=\left\langle x,h,t,z\ \middle|\
[t,x]=[t,h]=1,\quad zxz^{-1}=hx,\quad
z(h^m x)z^{-1}=h^m\right\rangle
\end{equation}
for the block $N(-1,-m)$; see also~\cite[Lemma~5]{Asph}.
Here $h$ is the second surgery meridian.
Put
\[
y=h^m x,\qquad u=[y,x^{-1}],\qquad \delta=[z^{-1},t].
\]
The fundamental groups of the faces $P_1\x D$ and $C\x Q_1$
have generating triples $(x,y,\delta)$ and $(u,t,z)$, respectively.
The loops $u$ and $\delta$ run along $C$ and $D$ in the torus
$C\x D$ where the two faces meet before truncation.
Take a copy $G'_1$ of $G_1$, with corresponding generators
$x',h',t',z'$ and words $y',u',\delta'$. Choose compatible boundary bases so that the
factor interchange takes $(x,y)$ to $(t'^{-1},z'^{-1})$, and hence
$u$ to $\delta'$. Van Kampen gives
\begin{equation}\label{eq:exterior-group}
\begin{split}
\pi_1(E_m)=\big\langle G_m,G'_1,\mu\ \big|\ {}&
x=t'^{-1},\quad y=z'^{-1},\quad \delta=u',\\
&\mu t\mu^{-1}=x'^{-1},\quad
\mu z\mu^{-1}=y'^{-1},\quad
\mu u\mu^{-1}=\delta'\big\rangle .
\end{split}
\end{equation}
The defining relations of both block groups are included.
The first three relations glue one pair of faces; gluing the
other pair introduces the meridian $\mu$.
The boundary subgroup is $\langle u,\delta,\mu\rangle\cong\Z^3$.
Since $E_m$ is compact with nonempty boundary, it admits a handle
decomposition with no $4$--handles. Its asphericity therefore shows
that it has the homotopy type of a finite aspherical $3$--complex.
\end{remark}
\endgroup

The proposition already distinguishes infinitely many pairs
$(S^4,F_m)$, since a diffeomorphism of pairs lifts to a diffeomorphism
of their double branched covers. A diffeomorphism of compact exteriors
also lifts to their double covers. The next lemma allows for a possible
change of meridian under the lift.

\begin{lem}\label{lem:surgeries}
Let $\mu_L,u,v$ be the meridian and product longitudes on
$\partial\widehat E_m$, with $u,v$ coming from $C,D$.
Torus surgery on $L\subset X_m$ with any slope
$\mu_L+pu+qv$, $p,q\in\Z$, gives a manifold with maximal absolute
small perturbation Seiberg--Witten invariant $q_m$.
\end{lem}

\begin{proof}
The torus $L$ pairs trivially with the basis $A,B$ of $H_2(X_m)$
and is therefore nullhomologous.
Its meridian generates $H_1(\widehat E_m)\cong\Z$.
The longitudes $u,v$ bound truncated copies of $P_1,Q_1$ in the
product faces of $\widehat E_m$, so they vanish in its first homology.
Every torus surgery of multiplicity $1$ therefore gives a manifold
with $H_1=0$, $\chi=4$, $\sigma=0$, and the same hyperbolic basis
$A,B$, represented by surfaces of genus $2$.
The adjunction argument in Proposition~\ref{prop:SW} again leaves
only the two candidate basic classes.

For $d_0\in D$, the truncated surfaces $P_i\x\{d_0\}$ cap off
after surgery with slope $u$ to two tori of square zero. Let $I$ be the semicircle of the normal circle on the
$q_0$ side of $D$. The two capping disks together with the annulus
$C\x\{d_0\}\x I$ bound $D^2\x I$ in the attached piece. Replacing
the disks by this annulus gives a surface isotopic to $A$, so the
sum of the two tori represents $A$.
Adjunction forces any basic class to evaluate trivially on both,
whereas the candidate restriction evaluates $\pm2$ on $A$.
Thus the summed invariant extending that restriction is zero.
The surgery with slope $v$ gives the same conclusion by splitting $B$.
Both resulting manifolds have $b_1=1$ and $b_2^+=2$, so the usual
adjunction inequality applies. The two auxiliary sums in the
gluing formula therefore vanish for either candidate
restriction. The invariant after surgery with slope $\mu_L+pu+qv$
equals that of $X_m$, up to the homology orientation sign.
Taking the maximum of absolute values gives $q_m$.
\end{proof}

\begin{proof}[Proof of the infinite family assertion of Theorem~\ref{thm:main}]
Suppose there is an orientation preserving diffeomorphism
$f\colon E_m\to E_\ell$. Alexander duality gives $H_1(E_m)\cong\Z$,
so $\widehat E_m\to E_m$ is its unique connected double cover.
Thus $f$ lifts to an orientation preserving diffeomorphism
$\widehat f\colon\widehat E_m\to\widehat E_\ell$.

The meridian generates $H_1(\widehat E_m)$, and $u,v$ span the
kernel of $H_1(\partial\widehat E_m)\to H_1(\widehat E_m)$.
Since $\widehat f$ induces an isomorphism on first homology,
the image meridian has class $\pm\mu_L+pu+qv$.
Either orientation of this circle gives the same surgery, so we take the plus sign.

Attach $T^2\x D^2$ to $\widehat E_\ell$ using the original
attachment for $X_m$ followed by $\widehat f$, and call the result $X'$.
By construction, $\widehat f$ extends to a diffeomorphism
$X_m\cong X'$, so the maximal absolute Seiberg--Witten invariant
of $X'$ is $q_m$. Viewed as torus surgery on $L\subset X_\ell$,
$X'$ has the image meridian as slope, so
Lemma~\ref{lem:surgeries} gives $q_\ell$ for the same invariant.
Hence $q_m=q_\ell$.

Since the $q_m$ are unbounded, the compact exteriors have infinitely
many oriented diffeomorphism types. Each unoriented type has at most
two oriented types, so an infinite subfamily is pairwise
nondiffeomorphic without an orientation restriction.
\end{proof}

\begin{rmk}\label{rmk:quadrics}
We believe that the branch tori in the real quotients of arithmetic
fake quadrics constructed in Szab\'o's recent preprint~\cite{SzaboQuadrics}
may give further examples with aspherical complements.
At least some of the quotients are homotopy $4$-spheres, and Szab\'o points out (private communication) that one may identify them with the standard $S^4$ by triangulating them with LLM assistance.
\end{rmk}

\smallskip
\bibliographystyle{amsplain}
\bibliography{surface_knots}
\end{document}